\documentclass[reqno,11pt]{amsart}
\usepackage{graphicx,amsfonts,amssymb,amsmath,amsthm,amscd,mathtools}
 \usepackage{enumitem,changepage,tikz-cd}

 \usepackage{scalerel,xcolor}
 \usepackage[dvipsnames]{xcolor}
 \usepackage[T1]{fontenc}

\usepackage{geometry}
\usepackage[
    backend=biber,
    style=numeric,
    giveninits=true,
    maxnames=99,
    maxalphanames=4,
    doi=false,
    url=false,
    isbn=false
]{biblatex}

\renewbibmacro{in:}{}
\AtEveryBibitem{%
  \clearfield{pages}%
}
\DeclareFieldFormat[article]{title}{#1}

\DeclareBibliographyDriver{article}{%
  \usebibmacro{bibindex}%
  \usebibmacro{begentry}%
  \printnames{author}%
  \setunit{\addperiod\space}%
  \printfield[title]{title}%
  \setunit{\addperiod\space}%
  \printfield{journaltitle}%
  \setunit{\addspace}%
\iffieldundef{volume}
  {%
    \iffieldundef{number}
      {}
      {\printtext{No.\addnbspace}\printfield{number},}%
  }
  {%
    \printfield{volume}%
    \iffieldundef{number}
      {}
      {\printtext[parens]{\printfield{number}}}%
  }
  \setunit{\addspace}%
  \printdate%
  \setunit{\addperiod}%
  \usebibmacro{finentry}%
}
\usepackage{zref-clever}

\usepackage[colorlinks,allcolors=blue]{hyperref}

\zcsetup{nameinlink=false}

\newcommand{\cref}[1]{\zcref{#1}}
\newcommand{\Cref}[1]{\zcref[S]{#1}}

\def\darrow{\mathrel{\ThisStyle{\ooalign{$\SavedStyle\rightarrow$\cr%
  \hfil\textcolor{white}{\rule{2\LMpt}{1\LMex}}\kern2\LMpt\hfil}}}}

\ExplSyntaxOn
\cs_new_protected:Npn \bb_make_shorthand:nn #1#2
  {
    \clist_map_inline:nn { A,B,C,D,E,F,G,H,I,J,K,L,M,N,O,P,Q,R,S,T,U,V,W,X,Y,Z,GL,SL,Sp,MT }
      {
        \cs_if_exist:cTF {#1##1}
          { } 
          { \cs_new_protected:cpn {#1##1} { #2{##1} } }
      }
  }
\bb_make_shorthand:nn {c}{\mathcal}
\bb_make_shorthand:nn {r}{\mathrm}
\bb_make_shorthand:nn {b}{\mathbb}
\bb_make_shorthand:nn {bf}{\mathbf}
\bb_make_shorthand:nn {scr}{\mathscr}
\bb_make_shorthand:nn {f}{\mathfrak}
\ExplSyntaxOff

\numberwithin{equation}{section}

\makeatletter
\@namedef{subjclassname@2020}{
  \textup{2020} Mathematics Subject Classification}
\makeatother

\makeatletter
\def\MR#1{}%
\def\MRhref#1#2{}
\makeatother

\def\Imag{\operatorname{Im}}

\ExplSyntaxOn
\cs_new_protected:Npn \bb_make_shorthandd:nn #1#2
  {
    \clist_map_inline:nn { Re,Im,Sym,Supp,Sh,PSL,Hilb,Spec,Hdg,Aut,id,codim,Hom,Reg,Sing,End,rk,gr,MHM,MTM,MFW,Ext,HM,MF,DR,Hol,MM,sp,LS,Coh,img,coker,trdeg,Pic,Proj,ColumnSpan,NS,Nef,vol,Eff }
      {
        \cs_if_exist:cTF {#1##1}
          { } 
          { \cs_new_protected:cpn {#1##1} { #2{##1} } }
      }
  }
\bb_make_shorthandd:nn {}{\operatorname}
\ExplSyntaxOff

\ExplSyntaxOn
\cs_new_protected:Npn \bb_make_shorthanddd:nn #1#2
  {
    \clist_map_inline:nn { alg,an,tf,prim,tr,dvol,reg,Hod,qu,loc,nilp,unip,MTS,MHS,pt,MS,good,ss,triv,eucl,BB,mg,BBH,nilp,unip,irr,sep,old,new,rat }
      {
        \cs_if_exist:cTF {#1##1}
          { } 
          { \cs_new_protected:cpn {#1##1} { #2{##1} } }
      }
  }
\bb_make_shorthanddd:nn {}{\mathrm}
\ExplSyntaxOff

\mathchardef\mhyphen="2D

\renewcommand{\phi}{\varphi}

        \newtheorem{thm}{Theorem}[section]

        \newtheorem{lem}[thm]{Lemma}
        \newtheorem{prop}[thm]{Proposition}
        \newtheorem{cor}[thm]{Corollary}
        \newtheorem{namedtheoreminner}[thm]{\namedtheoremname}

\theoremstyle{definition}

        \newtheorem{rmk}[thm]{Remark}

\theoremstyle{remark}

\zcRefTypeSetup{conj}{
  Name-sg = Conjecture,
  name-sg = conjecture,
  Name-pl = Conjectures,
  name-pl = conjectures,
}

\zcRefTypeSetup{thm}{
  Name-sg = Theorem,
  name-sg = Theorem,
  Name-pl = Theorems,
  name-pl = Theorems,
}

\zcRefTypeSetup{prop}{
  Name-sg = Proposition,
  name-sg = Proposition,
  Name-pl = Propositions,
  name-pl = Propositions,
}

\zcRefTypeSetup{problem}{
  Name-sg = Problem,
  name-sg = problem,
  Name-pl = Problems,
  name-pl = problems,
}

\zcRefTypeSetup{question}{
  Name-sg = Question,
  name-sg = question,
  Name-pl = Questions,
  name-pl = questions,
}

\zcRefTypeSetup{claim}{
  Name-sg = Claim,
  name-sg = claim,
  Name-pl = Claims,
  name-pl = claims,
}

\zcRefTypeSetup{goal}{
  Name-sg = Goal,
  name-sg = goal,
  Name-pl = Goals,
  name-pl = goals,
}

\zcRefTypeSetup{cor}{
  Name-sg = Corollary,
  name-sg = corollary,
  Name-pl = Corollaries,
  name-pl = corollaries,
}

\zcRefTypeSetup{lem}{
  Name-sg = Lemma,
  name-sg = lemma,
  Name-pl = Lemmas,
  name-pl = lemmas,
}

\zcRefTypeSetup{notation}{
  Name-sg = Notation,
  name-sg = notation,
  Name-pl = Notations,
  name-pl = notations,
}
\zcRefTypeSetup{setup}{
  Name-sg = Setup,
  name-sg = setup,
  Name-pl = Setups,
  name-pl = setups,
}
\zcRefTypeSetup{remarks}{
  Name-sg = Remarks,
  name-sg = remarks,
  Name-pl = Remarks,
  name-pl = remarks,
}

\AddToHook{env/thm/begin}{\zcsetup{countertype={thm=thm}}}
\AddToHook{env/lem/begin}{\zcsetup{countertype={thm=lemma}}}
\AddToHook{env/prop/begin}{\zcsetup{countertype={thm=prop}}}
\AddToHook{env/cor/begin}{\zcsetup{countertype={thm=cor}}}
\AddToHook{env/claim/begin}{\zcsetup{countertype={thm=claim}}}
\AddToHook{env/conj/begin}{\zcsetup{countertype={thm=conj}}}
\AddToHook{env/defn/begin}{\zcsetup{countertype={thm=definition}}}
\AddToHook{env/notn/begin}{\zcsetup{countertype={thm=notation}}}
\AddToHook{env/setup/begin}{\zcsetup{countertype={thm=setup}}}
\AddToHook{env/rmk/begin}{\zcsetup{countertype={thm=remark}}}
\AddToHook{env/rmks/begin}{\zcsetup{countertype={thm=remarks}}}
\AddToHook{env/problem/begin}{\zcsetup{countertype={thm=problem}}}
\AddToHook{env/question/begin}{\zcsetup{countertype={thm=question}}}
\AddToHook{env/eg/begin}{\zcsetup{countertype={thm=example}}}
\AddToHook{env/goal/begin}{\zcsetup{countertype={thm=goal}}}
\AddToHook{env/namedtheoreminner/begin}{\zcsetup{countertype={thm=thm}}}

\renewcommand{\bar}[1]{\overline{#1}}

\usepackage{color}
 
\title{The asymptotic slopes of $\bar\cM_g$ and $\bar\cA_g$}
\date{\today}
\author{Benjamin Bakker} 
\address{\noindent B. Bakker:  Department of Mathematics, University of Chicago, Eckhart Hall, 5734 S. University Ave., Chicago, IL 60637, USA.}
\email{bakker.uchicago@gmail.com}

\author{Samuel Grushevsky}
\address{\noindent S. Grushevsky:  Department of Mathematics and Simons Center for Geometry and Physics, Stony Brook University, Stony Brook, NY 11794-3651}
\email{samuel.grushevsky@stonybrook.edu}

\begin{document}

\begin{abstract}
We prove that the slope of the cone of effective divisors on $\bar\cM_g$ has order $(\log g)^{-2}$, and in particular goes to zero, as $g\to \infty$. For the upper bound, we bound the volumes of divisors $s\lambda-\delta$ using Mirzakhani's asymptotics of Weil--Petersson volumes. For the lower bound, we use asymptotic bounds on the moduli of embedded annuli in Riemann surfaces due to Buser--Sarnak to produce analytic test curves via plumbing, and use them to test the pseudo-effectivity of $s\lambda-\delta $. We also improve the known lower bounds for the effective slope of $\bar \cA_g$ stemming from the works of Siegel, Freitag, and Eichler. This shows that the effective slope of $\bar\cA_g$ goes to zero as $g^{-1}$, as $g\to\infty$.
\end{abstract}
\maketitle
\section{Introduction}

We work over $\bC$, and let $\bar \cM_g$ be the Deligne--Mumford moduli stack of stable curves of genus $g$, let $\lambda$ be its Hodge class, i.e.~the class of the Hodge line bundle $L$, and let $\delta$ be the class of the total boundary $\partial\bar\cM_g$. To avoid exceptional cases in many formulas, we assume $g\geq 2$ throughout. The {\em effective slope} is the slope of the cone of effective divisors:
\begin{equation}\label{eq:slope}
 s_{\bar\cM_g}\coloneqq \inf\left\{s\in\bQ\mid s\lambda-\delta\in\mathrm{Eff}(\bar\cM_g)\right\}.
\end{equation}
This notion was first systematically studied by Harris and Morrison in \cite{hamo}. Chen, Farkas, and Morrison ask in \cite[Prob.~0.1]{CFM} whether these effective slopes have a limit as $g\to\infty$, and what is
its value. We answer this question in the strongest way, by determining the asymptotics of the slope as the genus increases.

\begin{thm}\label{thm:main}
There are absolute constants $0<c<C$ such that
\[
 \frac{c}{(\log g)^2}\le s_{\bar\cM_g}\leq \frac{C}{(\log g)^2}.
\]
\end{thm}
As a consequence, it follows that $\lim s_{\bar\cM_g}=0$, thereby resolving \cite[Prob.~0.1]{CFM}. As a further consequence, Dawei Chen's guess is confirmed, Ian Morrison wins his bet against Gavril Farkas (and we wish them an enjoyable dinner!), and the authors are eligible for the First Morrison Prize.

\smallskip
The slope conjecture of Harris and Morrison \cite{hamo} was that the effective divisors on $\bar\cM_g$ of minimal slope were the Brill-Noether divisors, which would imply that $s_{\bar\cM_g}=6+12/(g+1)$ if $g+1$ is not prime. This was disproved by Farkas and Popa \cite{farkaspopa} who constructed divisors of smaller slopes for $g\ge 10$.  The best previously known lower bounds for the effective slope, for $g\to\infty$, were of order $1/g$. Harris and Morrison \cite{hamo} constructed a family of moving curves heuristically implying that $s_{\bar\cM_g}\ge 576/5g$. Pandharipande proved in \cite{Pand} (see also \cite[\S3.4]{CFM}) that $s_{\bar\cM_g}\ge60/(g+4)$. Dawei Chen in \cite{Chen} used Teichm\"uller curves to get a heuristic asymptotical lower bound also of $576/5g$, and conjectured that this is the correct asymptotics (see also \cite[p.~132]{CFM}). However, Chen informed us that, as explained to him by Zorich, the difference in normalization of volumes of strata of differentials in various papers in the literature adjusts his heuristic bound by factor of $4$, to yield $s_{\bar\cM_g}\ge 144/5g$. The effective slope was further studied by Fedorchuk in his dissertation and surveyed by Fedorchuk and Smyth \cite{FeSm}.
 
As we prove, the actual asymptotic decay rate of $s_{\bar\cM_g}$ is different from $1/g$. Our upper bound demonstrates for the first time that there exist effective divisors on $\bar\cM_g$ of slope less than $6$ (and in fact, for any given constant $s>0$, of slope less than $s$ as long as $g$ is sufficiently large), and also disproves the elliptic slope conjecture of Bujokas--Patel \cite[Conj.~2.14]{BP} on elliptic Hurwitz spaces. Indeed, their \cite[Thm.~2.15]{BP} shows that if their elliptic slope conjecture held, it would imply $s_{\bar\cM_g}\ge 5$ for all $g$.

\smallskip
Our idea for obtaining the upper bound for the effective slope stems from Tai's approach in \cite{tai} to showing existence of suitable Siegel cusp forms on the moduli space of principally polarized abelian varieties $\cA_g$. Indeed, we recall the definition
\begin{equation}\label{eq:slopeAg}
 s_{\bar\cA_g}\coloneqq \inf\left\{s\in\bQ\mid s\lambda-\delta\in\mathrm{Eff}(\bar\cA_g)\right\}
\end{equation}
of the effective slope for any toroidal compactification $\bar\cA_g$ of $\cA_g$, where $\delta$ denotes its total (reduced) boundary divisor; the fact that this definition does not depend on the choice of the toroidal compactification, and that the slope can in fact be computed on Mumford's partial toroidal compactification $\cA_g'$, which is a subset of any $\bar\cA_g$, is due to Hulek \cite[Appendix]{grsmslope}. 

As elucidated in \cite[Thm.~5.19]{grsurvey} by the second author, based on an idea of Salvati Manni, Tai's approach to getting an upper bound for $s_{\bar\cA_g}$ works by restricting sections of the Hodge bundle on $\cA_g$ to multiples of the boundary and comparing the volume of the Hodge bundle on $\cA_g$ to that of its restriction. In the language of modular forms, this means comparing the dimensions of the spaces of Siegel modular forms with the dimensions of spaces of Siegel-Jacobi forms obtained as coefficients of their Fourier-Jacobi expansions. In particular, this implies (see \cite[Cor.~5.20]{grsurvey}) the upper bound $s_{\bar\cA_g}\leq 4\pi^2 e/g$. Since the asymptotics of $s_{\bar\cA_g}$ are different from those of $s_{\bar\cM_g}$ by the theorem above, our theorem implies in particular that for $g$ sufficiently large there exist Siegel modular forms of slope close to $4\pi^2e/g$ that must then automatically vanish identically on $\cM_g$. 

Lower bounds for $s_{\bar\cA_g}$ have a long history, mostly from the point of view of studying Fourier-Jacobi expansions of Siegel modular forms --- where the first non-zero term records the vanishing order of a modular form. An idea to obtain lower bounds for $s_{\bar\cA_g}$ (equivalently, upper bounds for the vanishing order of Siegel modular forms of a given weight) dates back in particular to Freitag \cite{freitag} and Eichler \cite{eichler}, and is reviewed in \cite[Thm.~2.2]{bruinier_et_al}. The best explicit lower bound for $s_{\bar\cA_g}$ available in the literature seems to be due to Poor and Yuen \cite[p.~217]{pooryuen}. Their setup uses the bound for the shortest vector in real $g$-dimensional lattice packings (which we'll denote $\delta_g$), and ends up yielding a factor of $\delta_g^2$. We give a complete argument in this spirit, where by keeping track of the geometry more carefully, we obtain a bound in terms of $\delta_{2g}$, and its leading order coincides with Tai's upper bound. Our main result on $s_{\bar\cA_g}$ is thus that it asymptotically decays as $1/g$, more precisely
\begin{thm}\label{thm:barAg}
    The following bounds hold for the slope of $\bar\cA_g$: 
    \[\frac{2\pi^2}{\sqrt[g]{(g+1)!}}\leq s_{\bar\cA_g}\leq \frac{(2\pi)^2}{\sqrt[g]{g!}\sqrt[g]{2\zeta(2g)}}\,.\]
\end{thm}
Here the new content is of course the lower bound, as the upper bound is \cite[Thm.~5.19]{grsurvey}. Using Stirling's formula, the above theorem gives
\[(1+o(1))\frac{2\pi^2e}{g}\leq s_{\bar\cA_g}\leq(1+o(1))\frac{4\pi^2e}{g}.\]

As remarked above, in algebraic geometry lower bounds on slope can be proven using moving curves, since any such curve must intersect an effective divisor non-negatively. The lower bounds in \Cref{thm:main,thm:barAg} are proven using an analytic analog: through every point there is a family over a punctured disk (plumbing families in the former and nilpotent orbits in the latter) on which the curvature of the Hodge metric is uniformly controlled by the Poincar\'e metric and whose ``size'' can be asymptotically bounded by results of Buser--Sarnak \cite{busersarnak} on embedded annuli (for $\cM_g$) and minimal period lengths (for $\cA_g$). Given a global section of a power of the Hodge bundle, we may take such a disk through the point where the maximum of the Hodge norm is achieved, and since the log of the Hodge norm obeys a maximum principle, we may control the order of vanishing of the section at the boundary in terms of the size of the disk. We hope that this analytic viewpoint may find further applications in algebraic geometry.

\smallskip
Throughout the text, we write $A\ll B$ to mean that $A\leq cB$ for a positive constant $c$ that is independent of the genus or anything else. The constants that appear in \Cref{thm:main} can be made effective with more work, but we do not pursue this here.

\smallskip
\subsection*{AI Disclosure}
The idea to apply Tai's methodology for getting an upper bound on $s_{\bar\cA_g}$ to get an upper bound for $s_{\bar\cM_g}$ is already in \cite[Rem.~5.21]{grsurvey}, and we in fact worked in 2016 to implement this, obtaining the basic estimate below and the result for the separating boundary of $\bar\cM_g$. At the time the volume asymptotics for the nonseparating boundary seemed insufficient. We have now used ChatGPT 6 Astra to push this method to try to get a better bound for the nonseparating degenerations, which yielded the trick of repeatedly restricting to the boundary a growing number of times --- which is the improvement that makes the desired upper bound machinery work. The nice argument of using an explicit plumbing disk to obtain the lower bound for $s_{\bar\cM_g}$, which luckily happens to be of the same order, was found by Astra. We have benefitted from ChatGPT for academic researchers provided for free by OpenAI. The paper was entirely written by the authors; Astra helped check for errors in the final stages.

\subsection*{Acknowledgements} Both authors thank the CIMAT in Guanajuato, Mexico for supplying a supportive research environment where this work began in 2016. The first author was partially supported by NSF DMS-2401383.

\section{Upper bounds via volume}
In this section we will derive an upper bound for $s_{\bar\cM_g}$. This will combine various elementary computations for the forgetful and gluing maps of moduli spaces, which are now quite standard, with using what we call a basic estimate for dimensions of spaces of sections, by filtering by vanishing orders along a divisor. This idea is motivated by Tai's approach \cite{tai} to the Kodaira dimension of $\cA_g$, and as input it will use Mirzakhani's recursions \cite{random} for the Weil-Petersson volumes of moduli spaces.

\subsection{Divisors on $\bar\cM_{g,n}$}
As usual $\bar\cM_{g,n}$ denotes the moduli of stable nodal genus $g$ curves with $n$ distinct labeled marked points, $\lambda$ denotes the Hodge class on it, pulled back from $\bar\cM_g$ under the forgetful map $\pi:\bar\cM_{g,n}\to\bar\cM_g$, and $\psi_i$ denotes the class of the cotangent line bundle at the $i$'th marked point. We then write $\kappa\coloneqq\psi+12\lambda-\delta$ for the kappa class on $\bar\cM_{g,n}$, where $\psi\coloneqq\sum_i \psi_i$ is the total psi class and $\delta=\delta_{\irr}+\delta_\sep$ is the total boundary.  Here $\delta_{\irr}$ is the irreducible boundary divisor whose generic point is a 1-nodal irreducible curve, and $\delta_\sep\coloneqq\sum_{h,S} \delta_{h,S}$ where $\delta_{h,S}$ is the divisor whose generic point is a 1-nodal reducible curve with one component of genus $h$ pointed by $S$, and the sum goes over all $0\leq h\leq \lfloor g/2\rfloor$ and all subsets $S$ of $[n]=\{1,\ldots,n\}$ with the condition that $S$ must have at least two points if $h=0$ (except that if $h=g/2$, we only take one of $S$ and $[n]\setminus S$ in the sum). We recall that $\kappa$ is ample while each $\psi_i$ is nef, which we will use repeatedly. In various formulas below, we will want to sum over $h=1,\dots,\lfloor g/2\rfloor$, and this will sometimes lead to a problem with a missing factor of $2$ or $1/2$ with the $h=g/2$ term, for $g$ even. As we are only interested in asymptotics, we will simply write $\ll$ instead of $\leq$ in some of these formulas, not to belabor this issue.

We'll have some exceptional notation for $\bar\cM_g$ and $\bar\cM_{g,1}$.  On $\bar\cM_g$, we'll often write $\delta_{h}=\delta_{h,\varnothing}$, while on $\bar\cM_{g,1}$, $\delta_h$ will denote the boundary component whose generic point has a genus $h$ component containing the marked point, and thus $h$ will now range from $1$ to $g-1$.
\subsection{Volume asymptotics}
Our main input for the upper bound is the work of Mirzakhani on the asymptotics of the Weil--Petersson volumes of $\cM_{g,n}$. We reserve notation with ``V''s for Weil--Petersson volumes of $\bar\cM_{g,n}$ for the K\"ahler form $[\omega_{WP}]\coloneqq 2\pi^2\kappa$, which is the usual convention in the Teichm\"uller geometry literature, used by Mirzakhani.

In the notation of \cite[Theorem 4.4]{mirzakhani}, the Weil--Petersson volumes of the bordered moduli spaces (that is, of the moduli of genus $g$ Riemann surfaces with $n$ totally geodesic boundary components of hyperbolic lengths $L_1,\dots,L_n\geq 0$) are
\[V_{g,n}(L_1,\ldots,L_n)\coloneqq \frac{1}{(3g-3+n)!}\left(\left(2\pi^2\kappa+\frac{1}{2}\sum_{i=1}^nL_i^2\psi_i\right)^{3g-3+n}\right)_{\bar\cM_{g,n}}\]
and hence for any $x_i\ge 0$
\[\left(\left(\kappa+\sum_{i=1}^nx_i\psi_i\right)^{3g-3+n}\right)_{\bar\cM_{g,n}}=\frac{(3g-3+n)!}{(2\pi^2)^{3g-3+n}}V_{g,n}(2\pi\sqrt{x_1},\ldots,2\pi\sqrt{x_n}).\]
We set $V_{g,n}\coloneqq V_{g,n}(0\ldots,0)$ to be the Weil-Petersson volume of $\bar\cM_{g,n}$ and $V_{g}\coloneqq V_{g,0}$ to be the volume of $\bar\cM_g$.

We will need the following volume asymptotics.
\begin{thm}[Mirzakhani]\hspace{1in}
\begin{enumerate}
    \item \[V_{g,n}(2\pi\sqrt{x_1},\ldots,2\pi\sqrt{x_n})\leq e^{\pi\sum_i\sqrt{x_i}}\cdot V_{g,n}\,.\]
    \item For $g\geq 2$ and any $n\geq 0$,\[V_{g-1,n+2}\ll V_{g,n}\,.\]
    \item \[\frac{1}{V_{g}}\sum_{h=1}^{\lfloor g/2\rfloor}V_{h,1}V_{g-h,1}\ll \frac{1}{g}\,.\]
\end{enumerate}
    
\end{thm}
\begin{proof}
    (1) is \cite[Lemma 3.2(2)]{random}. (2) is \cite[Lemma 3.2(3)]{random} for $n\geq 2$, and \cite[Theorem 3.5(3)]{random} otherwise. (3) is \cite[Lemma 3.3]{random} (see the Remark on p.~283).
\end{proof}
Rewriting the volumes in terms of intersection numbers yields:
\begin{cor}\label{estimates}For any $g\geq 2$ and any $x_i\geq 0$ we have:
\begin{enumerate}
    \item\label{est1} \[\left(\left(\kappa+\sum_{i=1}^nx_i\psi_i\right)^{3g-3+n}\right)_{\bar\cM_{g,n}}\leq e^{\pi\sum_i\sqrt{x_i}}\cdot (\kappa^{3g-3+n})_{\bar\cM_{g,n}}\]
    \item\label{est2} \[\left(\kappa^{3g-4+n}\right)_{\bar\cM_{g-1,n+2}}\ll \frac{1}{3g-3+n}\left(\kappa^{3g-3+n}\right)_{\bar\cM_{g,n}}\]
    \item\label{est3} 
    \[\sum_{h=1}^{\lfloor g/2\rfloor}\binom{3g-4}{3h-2}(\kappa^{3h-2})_{\bar\cM_{h,1}}(\kappa^{3g-3h-2})_{\bar\cM_{g-h,1}}\ll \frac{1}{g(3g-3)}(\kappa^{3g-3})_{\bar\cM_{g}}\]
\end{enumerate}
\end{cor}

\subsection{Basic estimate}
We will obtain an upper bound for the slope by starting with a sufficiently positive divisor $D$, and then estimating the number of sections of multiples of $D-aE$, for some effective divisor $E$, basically by filtering sections of $D$ by their order of vanishing along $E$. 

Let $X$ be a smooth projective variety of dimension $d\coloneqq\dim X$. For notational simplicity, for a $\bZ$-divisor $D$ on $X$ we write $h^0(X,D)\coloneqq h^0(X,\cO_X(D))$. The volume of a $\bQ$-divisor $D$ is then defined to be
\[\vol_{X}(D)\coloneqq\lim_{m\to \infty}\frac{h^0(X,mD)}{m^d/d!},\]
where the limit is taken over sufficiently divisible integers $m$. The limit in fact always exists \cite[Rem.~2.2.50]{lazarsfeld}, but for $D$ ample this is easily seen from Serre vanishing since then $h^0(X,mD)=\chi(mD)$ for all $m$ sufficiently large and sufficiently divisible.  In particular, if $D$ is ample then we have
\[\vol_X(D)=D^{d}.\]
We recall that the volume function extends continuously to $N^1(X)_\bR$ \cite[Cor. 2.2.45]{lazarsfeld}, and in particular is integrable on any compact subset of it, which we will use for finite intervals only. For a prime divisor $E$ on $X$, the restricted volume is defined as:
\[\vol_{X|E}(D)\coloneqq\limsup_{m\to\infty}\frac{1}{m^{d-1}/(d-1)!}\rk\Big(H^0(X,mD)\to H^0(E,mD|_E)\Big),\]
which extends continuously to the big cone, see \cite[Thm. 5.2(b)]{ELMNP}. Obviously we have
\[\vol_{X|E}(D)\leq \vol_E(D|_E).\]

The following bound is obtained by restricting to the $m(b-a)$'th order neighborhood of $E$ in the above limit, and is a suitable generalization of the method applied by Tai \cite{tai} to compute the dimension of the space of canonical sections on $\bar\cA_g$, as elucidated in \cite[Thm.~5.19]{grsurvey} following some communications with Salvati Manni.

\begin{lem}\label{basic est lem}
Assume $X$ is smooth of dimension $d$, $D$ is a big $\bQ$-divisor on $X$, and $f:Y\to X$ is a morphism from a smooth variety $Y$, finite onto its image, whose (reduced) image is a divisor $E\subset X$. Then for any $0\leq a\leq b$,
    \[\vol_X(D-aE)-\vol_X(D-bE)\leq d\int_a^b\vol_Y(f^*(D-xE))dx.\]
\end{lem}
\begin{proof}Let $E=\sum_iE_i$ where the $E_i$ are prime.  Set $r_0\coloneqq\sup\left\{r\mid D-rE\in\overline{\Eff}(X)\right\}$. If $r_0\leq a$, there is nothing to prove, since both quantities on the left hand side are zero. For $b\leq r_0$, \cite[Theorem A]{BFJ} and \cite[Theorem B]{BFJ} give
\begin{align*}\vol_X(D-aE)-\vol_X(D-bE)&=d\sum_i\int_a^b\vol_{X|E_i}(D-xE)dx\\
&\leq d\sum_i\int_a^b\vol_{E_i}((D-xE)|_{E_i})dx\\
&\leq d\int_a^b\vol_Y(f^*(D-xE))dx.
\end{align*}
At $b=r_0$ this specializes to
\[\vol_X(D-aE)\leq d\int_a^{r_0}\vol_Y(f^*(D-xE))dx\]
which then also implies the claim for $a\leq r_0\leq b$. 
\end{proof}

\begin{rmk}
    We will in fact want to apply \Cref{basic est lem} to $\bQ$-divisors on smooth Deligne--Mumford stacks. Since volumes are limits over sufficiently divisible multiples, they are therefore computed on the coarse space. Moreover, intersection theory with $\bQ$-coefficients on a projective variety with only quotient singularities works just as well as in the smooth case, and so we have the same relationship between volumes of nef divisors and intersection numbers. Finally, \Cref{basic est lem} holds just as well on such a variety, as we may pull back to a resolution and compute the volume there. 
\end{rmk}

\subsection{Separating boundary}
We now apply the basic estimate to quickly bound the effective separating slope from above, i.e.~finding an explicit $T_g$ such that $\kappa-T_g\delta_\sep$ is pseudo-effective. To this end, recall that the boundary divisor $\delta_{h}\subset\bar\cM_g$ is the image of the map
\[f_h:\bar\cM_{h,1}\times\bar\cM_{g-h,1}\to \bar\cM_{g}\]
attaching the two markings $p$ and $q$ at a node.  Writing $\kappa=\pi_1^*\kappa+\pi_2^*\kappa$, and similarly for $\delta$ and $\psi$, we have\footnote{See for example \cite{faber}.} $f_h^*\kappa=\kappa$ and $f_h^*\delta=\delta-\psi$. 
By \Cref{estimates}\eqref{est1}, 
\[\left(\left(\kappa+x\psi\right)^{3h-2}\right)_{\bar\cM_{h,1}}\ll e^{\pi\sqrt{x}}(\kappa^{3h-2})_{\bar\cM_{h,1}}\,,\]
and so
\begin{align*}
    \left(\left(\kappa+x\psi\right)^{3g-4}\right)_{\bar\cM_{h,1}\times\bar\cM_{g-h,1}}&=\binom{3g-4}{3h-2}\left((\kappa+x\psi)^{3h-2}\right)_{\bar\cM_{h,1}}\left((\kappa+x\psi)^{3g-3h-2}\right)_{\bar\cM_{g-h,1}}\\
    &\ll e^{2\pi\sqrt{x}}\binom{3g-4}{3h-2}(\kappa^{3h-2})_{\bar\cM_{h,1}}(\kappa^{3g-3h-2})_{\bar\cM_{g-h,1}}\,.
\end{align*}
Thus, taking $f_\sep$ (as in \Cref{basic est lem}) to be the disjoint union of the maps $f_h$ for all $h$, \Cref{estimates}\eqref{est3} gives
\begin{align*}
    \vol_Y(\kappa+x\psi)&\ll e^{2\pi\sqrt{x}}\frac{1}{g(3g-3)}\vol_{\bar\cM_g}(\kappa)\,,
\end{align*}
so that for any sufficiently large~$r$
\begin{align*}
    (3g-3)\int_0^r\vol_Y(\kappa+x\psi)dx&\ll \sqrt{r}e^{2\pi\sqrt{r}}\frac{1}{g}\vol_{\bar\cM_g}(\kappa)\,,
\end{align*}
from which, by taking $T_g\coloneqq\left(\frac{\log g}{4\pi}\right)^2$ in \Cref{basic est lem}, we deduce
\[\vol_{\bar\cM_g}(\kappa)-\vol_{\bar\cM_g}(\kappa-T_g\delta_\sep)=o(\vol_{\bar\cM_g}(\kappa)).\]
Since $\kappa$ is ample, and thus has positive volume, this shows that the other term is also non-zero. This finally yields a bound for the ``separating type boundary'' effective slope:
\begin{prop}\label{compact type}
For $T_g\coloneqq\left(\frac{\log g}{4\pi}\right)^2$ and for any $g$ sufficiently large,
    \[\kappa-T_g\delta_\sep\in\overline{\Eff}(\bar\cM_g).\]
\end{prop}
\subsection{Nonseparating boundary}
We now deal with the boundary divisor $\delta_\irr$, which is known to control the effective slope $s_{\bar\cM_g}$ (see \cite[Cor.~1.2]{farkaspopa}, which shows that for any effective divisor of small slope the coefficient of $\delta_\irr$ is larger than the coefficients of all other boundary divisors). While the main idea is still to apply the basic estimate, it turns out that simply restricting to $\delta_\irr$ just does not give a sufficiently good bound. Thus instead we restrict a certain number of times, and then forget the marked points, and the trick is to get good enough bounds for both parts of the process, and then optimize the threshold when we pass from one computation to the other.

The irreducible component $\delta_{\irr}$ of the boundary $\bar\cM_{g,n}$ generically parameterizes irreducible curves, and is the image of the map
\[f_{\irr}:\bar\cM_{g-1,n+2}\to \bar\cM_{g,n}\]
attaching the last two marked points $p$ and $q$ at a node.  We have $f_\irr^*\kappa=\kappa$, $f_\irr^*\psi=\psi_\old\coloneqq \psi-\psi_\new$ where $\psi_\new\coloneqq \psi_{n+1}+\psi_{n+2}$, and $f_\irr^*\delta=\delta-\psi_\new$.

Fix $g,N$. For any $0\le k\le N$ and any sequence $0=t_0\leq t_1\leq\cdots\leq t_{N-k}\leq t_{N-k+1}$, consider the divisor 
\[D_{N-k}(t_1,\ldots,t_{N-k+1})\coloneqq \kappa+\sum_{i=1}^{N-k}t_i(\psi_{2i-1}+\psi_{2i})-  t_{N-k+1}\delta_\irr\]
on $\bar\cM_{g+k,2N-2k}$. We claim that if $D_N(T,\ldots,T)=\kappa+T(\psi-\delta_\irr)$ is not pseudo-effective on $\bar\cM_{g,2N}$ for some $T\geq 0$, then $D_{N-k}(t_1,\ldots,t_{N-k+1})$ is not pseudo-effective on $\bar\cM_{g+k,2N-2k}$ for any $k\leq N$ and any $0=t_0\leq t_1\leq\cdots\leq t_{N-k}\leq t_{N-k+1}\geq T$. 

Indeed, let $k\geq 0$ be minimal such that there exists a sequence $0=t_0\leq t_1\leq\dots\leq t_{N-k+1}\geq T$ such that $D_{N-k}(t_1,\ldots,t_{N-k+1})$ is pseudo-effective. Then for any $\epsilon>0$ there exists some $b\geq 0$ for which $\epsilon\kappa+D_{N-k}(t_1,\ldots,t_{N-k+1})-b\delta_\irr$ is numerically equivalent to an $\bR$-effective divisor whose support does not contain $\delta_\irr$.  By adding the nef $\psi_i$ classes we may then assume that $\epsilon\kappa +D_{N-k}(t,\ldots,t)$ is pseudo-effective (where we denote $t\coloneqq t_{N-k+1}+b\geq T$) and its numerical equivalence class is represented by an $\bR$-effective divisor which does not contain $\delta_\irr$ in its support. By adding $\frac{t-T}{T}\kappa$, the same holds for $\epsilon\kappa+D_{N-k}(T,\ldots, T)$. Clearly we then can't have $k=0$, and by restricting to $\delta_\irr$ we have that $D_{N-k+1}(T,\ldots,T)$ is pseudo-effective, which is a contradiction.

Now, if $D_{N-k}(t_1,\ldots,t_{N-k},T)$ is not pseudo-effective and thus has zero volume, then applying \Cref{basic est lem} to bound the difference in volumes of $D_{N-k}(t_1,\ldots,t_{N-k},t_{N-k})$ and $D_{N-k}(t_1,\ldots,t_{N-k},T)$ gives
\begin{align*}
    &\vol_{\bar\cM_{g+k,2N-2k}}\left(\kappa+\sum_{i=1}^{N-k}t_i(\psi_{2i-1}+\psi_{2i})-t_{N-k}\delta_\irr\right)\\
    &\leq (3g-3+2N+k)\int_{t_{N-k}}^{T}\vol_{\bar\cM_{g+k-1,2N-2k+2}}\left(\kappa+\sum_{i=1}^{N-k+1}t_i(\psi_{2i-1}+\psi_{2i})-t_{N-k+1}\delta_\irr\right)dt_{N-k+1}
\end{align*}
using that \[f_\irr^*\delta_\irr = \delta_\irr-\psi_\new+\sum_{p\in S\not\ni q}\delta_{h,S}\geq \delta_\irr -\psi_\new.\] 
If $\kappa+T(\psi-\delta_\irr)$ is not pseudo-effective on $\bar\cM_{g,2N}$, then applying this $N$ times using the above paragraph yields
\begin{align}\vol_{\bar\cM_{g+N}}(\kappa)&\leq\left(\prod_{k=1}^N(3g-3+2N+k)\right)\int_{0\leq t_1\leq\cdots\leq t_{N}\leq T}\vol_{\bar\cM_{g,2N}}\left(\kappa+\sum_{k=1}^Nt_k(\psi_{2k-1}+\psi_{2k})-t_N\delta_\irr\right)d\mathbf{t}\notag\\
&\leq\left(\prod_{k=1}^N(3g-3+2N+k)\right)\int_{0\leq t_1\leq\cdots\leq t_{N}\leq T}\vol_{\bar\cM_{g,2N}}\left(\kappa+\sum_{k=1}^Nt_k(\psi_{2k-1}+\psi_{2k})\right)d\mathbf{t}\notag\\
&\leq \left(\prod_{k=1}^N(3g-3+2N+k)\right)\int_{0\leq t_1\leq\cdots\leq t_{N}\leq T}e^{2\pi \sum_{k=1}^N\sqrt{t_k}}\vol_{\bar\cM_{g,2N}}(\kappa)d\mathbf{t}\notag\\
&\leq K^N\vol_{\bar\cM_{g+N}}(\kappa)\int_{0\leq t_1\leq\cdots\leq t_{N}\leq T}e^{2\pi \sum_{k=1}^N\sqrt{t_k}}d\mathbf{t}\notag\\
&\leq \frac{K^N}{N!}\vol_{\bar\cM_{g+N}}(\kappa)\left(\int_{0}^Te^{2\pi \sqrt{t}}dt\right)^N\notag\\
&\leq \frac{\left(K'\sqrt{T}e^{2\pi\sqrt{T}}\right)^N}{N!}\vol_{\bar\cM_{g+N}}(\kappa)\label{contra}
\end{align}
using \Cref{estimates}\eqref{est1} to get to the third line, the implicit constant $K$ from \Cref{estimates}\eqref{est2} to get to the fourth, and the elementary estimate $\int_0^Te^{2\pi \sqrt{t}}dt\ll \sqrt{T}e^{2\pi \sqrt{T}}$ to get to the sixth, after absorbing some absolute constants into $K'$. We are now ready to prove:

\begin{lem}\label{pseudo with points}
    Denoting $t_g\coloneqq\left(\frac{\log g}{6\pi}\right)^2$ and $N_g\coloneqq \lceil \sqrt{g}\rceil$, the divisor class $\kappa+t_g(\psi-\delta_\irr)$ is pseudo-effective on $\bar\cM_{g,2N_g}$ for any $g$ sufficiently large.
\end{lem}
\begin{proof} 
From the Taylor series of $e^x$ we have $e^N\geq \frac{N^N}{N!}$, so
\[\frac{(K'\sqrt{t_g}e^{2\pi\sqrt{t_g}})^{N_g}}{N_g!}\leq \left(\frac{K''\sqrt{t_g}e^{2\pi\sqrt{t_g}}}{N_g}\right)^{N_g}\leq\left(\frac{K'''g^{1/3}\log g}{g^{1/2}}\right)^{N_g}\to 0\]
which contradicts \eqref{contra}. Thus, by the above discussion, $\kappa+t_g(\psi-\delta_\irr)$ must be pseudo-effective.
\end{proof}
We now forget the marked points to deduce a pseudo-effectivity result on $\bar\cM_g$ itself. This is an elementary push-pull computation applied to the composition of forgetful maps,
\begin{lem}\label{remove points}
    For any $g\geq 2$, $n\geq 0$ and $T>0$, if $\kappa+T(\psi-\delta_\irr)$ is pseudo-effective on $\bar\cM_{g,n}$, then 
    \[\kappa-\frac{T}{1+\frac{n(1+T)}{2g-2}}\delta_\irr\]
    is pseudo-effective on $\bar\cM_g$.
\end{lem}
\begin{proof}Let $\pi:\bar\cM_{g,n+1}\to\bar\cM_{g,n}$ be the map forgetting the last marking. Then:
    \begin{itemize}
        \item $\kappa=\pi_*\psi_{n+1}^2$.
        \item $\pi_*\psi_{n+1}=2g-2+n$.
        \item $\pi^*\kappa=\kappa-\psi_{n+1}$, so $\pi_*(\psi_{n+1}\kappa)=(2g-2+n+1)\kappa$.
        \item $\pi^*(\psi-\delta_\irr)=\psi-\psi_{n+1}-\delta_\irr-\delta_\rat$ where $\delta_\rat=\sum_{i=1}^n\delta_{0;\{i,n+1\}}$ is the rational tail divisor.
    \end{itemize}
    Thus, 
    \[\kappa+t(\psi-\delta_\irr)=\pi^* (\kappa+t(\psi-\delta_\irr))+(1+t)\psi_{n+1}+t\delta_\rat\,.\]
    For any pseudo-effective divisor $E$ on $\bar\cM_{g,n+1}$ the pushforward $\pi_*(\psi_{n+1} E)$ is pseudo-effective, since $\psi_{n+1}$ is nef. Thus, since $\psi_{n+1}\delta_\rat=0$, if $\kappa+t(\psi-\delta_\irr)$ is pseudo-effective on $\bar\cM_{g,n+1}$ then so is
    \begin{align*}
    \frac{1}{(2g-1+n+t)}&\pi_*\big(\psi_{n+1} (\kappa+t(\psi-\delta_\irr))\big)\\ &=\frac{1}{2g-1+n+t}\big((2g-2+n)(\kappa+t(\psi-\delta_\irr))+(1+t)\kappa\big)\\
    &=\kappa+t'(\psi-\delta_\irr)\end{align*}
    on $\bar\cM_{g,n}$, where $t'=\frac{(2g-2+n)t}{2g-1+n+t}$. Observe that
    \[\frac{t'}{1+t'}=\frac{2g-2+n}{2g-2+n+1}\cdot \frac{t}{1+t}.\]
    Thus, applying this $n$ times starting from $\kappa+T(\psi-\delta_\irr)$ on $\bar\cM_{g,n}$, we deduce that $\kappa-T'\delta_\irr$ is pseudo-effective for
    \[\frac{T'}{1+T'}=\frac{2g-2}{2g-2+n}\cdot \frac{T}{1+T}.\]
    Solving for $T'$ we obtain the formula in the claim.
\end{proof}
We are now ready to prove:
\begin{prop}\label{pseudo without points}
    For $T_g=\left(\frac{\log g}{8\pi}\right)^2$ and for any $g$ sufficiently large,
    \[\kappa-T_g\delta_\irr\in\overline{\Eff}(\bar\cM_g).\]
\end{prop}
\begin{proof}
    Given \Cref{pseudo with points} and \Cref{remove points}, we need only observe that $1/8\pi<1/6\pi$ and \[\frac{1}{1+\frac{2N_g(1+t_g)}{2g-2}}\to 1\qquad \hbox{as\ }g\to\infty.\]
\end{proof}
\begin{cor} The following upper bound holds for the effective slope of $\bar\cM_g$:
    \[s_{\bar\cM_g}\ll\frac{1}{(\log g)^2}.\]
\end{cor}
\begin{proof}
    Combining \Cref{compact type,pseudo without points} shows that
    \[2\kappa-\left(\frac{\log g}{8\pi}\right)^2\delta=24\lambda-\left(2+\left(\frac{(\log g)^2}{64\pi^2}\right)\right)\delta\]
    is pseudo-effective for any $g$ sufficiently large.
\end{proof}
\section{Lower bounds via plumbing}
The lower bound in \Cref{thm:main} will be achieved by using plumbing families to construct analytic test curves. We therefore start with a brief self-contained summary of what we will need from plumbing, referring to Wolpert's survey \cite{wolpert} for this now somewhat standard complex analysis construction.

\subsection{Background on plumbing}\label{plumbing section}
Let $\Delta\coloneqq \{z\in\bC\mid |z|<1\}$ be the unit disk with coordinate $z$ and let $A(e^{-Y},1)\subset\Delta$ be the annulus inside it of modulus $Y$:
\[A(e^{-Y},1)\coloneqq \{z\in\bC\mid e^{-Y}<|z|<1\}\]
The circle $\{|z|=e^{-Y/2}\}\subset A(e^{-Y},1)$ is called the core of the annulus. Let $C$ be a smooth genus $g$ curve with a nonseparating embedded annulus $A(e^{-Y},1)$, that is suppose $C\setminus A(e^{-Y},1)$ is connected. By cutting along the core, and attaching two unit disks, the disk $\Delta_z$ with coordinate $z$ (agreeing with the coordinate $z$ on $A(e^{-Y},1)$), and the disk $\Delta_w$ with coordinate $w=e^{-Y}/z$, we obtain a curve $\widetilde C_0$ of genus $g-1$ equipped with two disjoint embedded unit disks $\Delta_z\sqcup\Delta_w\subset \widetilde C_0$ with coordinates $z,w$ and centers $p,q\in\widetilde C_0$, respectively.

For any $t\in\Delta^*$, we can excise from $\widetilde C_0$ the closed disks $|z|\leq|t|$ and $|w|\leq|t|$ and then glue the resulting annuli together via $w=t/z$. This defines a map $f:\Delta^*\to \cM_g$ corresponding to a family $\pi:\mathcal{C}\to\Delta^*$, with $C_{e^{-Y}}=C$, and whose limit as $t\to 0$ is the nodal curve $C_0$ obtained from $\widetilde C_0$ by attaching $p$ and $q$ to form a node. For any $t\in\Delta^*$, the curve $C_t$ naturally contains an embedded annulus $A(|t|,1)$ with coordinate $z$. We may also think of this family glued together from $\Delta_z\times\Delta_w\to\Delta$, $(z,w)\mapsto t=zw$, and 
\[\widetilde C_0\times \Delta\backslash\Big(\big\{(z,t)\in\Delta_z\times \Delta\mid |z|\leq |t|\big\}\cup\big\{(w,t)\in\Delta_w\times\Delta\mid |w|\leq |t|\big\} \Big)\,.\]
From this description  it is clear that $\bar f^*\delta_\irr$ is reduced, where we denote $\bar f:\Delta\to\bar\cM_g$ the extended family.

For any $t\in\Delta^*$ we can describe the Kodaira--Spencer map of this family as follows.  There is a natural cover of $C_t$ consisting of two sets: 
$$U_1\coloneqq A(|t|,1);\qquad U_2\coloneqq C_t\setminus \{|t|^{2/3}\leq|z|\leq|t|^{1/3}\}\,.$$ 
The intersection has two components, $U_1\cap U_2=A(|t|,|t|^{2/3})\sqcup A(|t|^{1/3},1)$. Over $\bC[\epsilon]/\epsilon^2$, the trivial extension $\gamma_0$ of the gluing at $t$ is given by the identity map of the $z$ coordinate embedding $A(|t|,1)$ into $A(|t|^{1/3},1)$ and by the map $w=t/z$ on $A(|t|,|t|^{2/3})$, whereas the gluing $\gamma$ from the family is given by $w=(t+\epsilon)/z$ on $A(|t|,|t|^{2/3})$. Since $\gamma^{-1}\gamma_0:z\mapsto (1+\frac{\epsilon}{t})z$, the \v{C}ech cocycle representing the Kodaira--Spencer class is then $\frac{z}{t}\frac{\partial}{\partial z}$ on $A(|t|,|t|^{2/3})$. If $\chi:\bR\to[0,1]$ is a fixed smooth cutoff function with $\chi|_{(-\infty,1/3)}=0$ and $\chi|_{(2/3,\infty)}=1$, then this is represented in Dolbeault cohomology by 
\[\mu\coloneqq \bar \partial\left( \chi\left(\frac{\log|z|}{\log|t|}\right)\frac{z}{t}\frac{\partial}{\partial z}\right)=-\chi'\left(\frac{\log|z|}{\log|t|}\right)\frac{1}{2|\log|t||}\frac{z}{t\bar z}\frac{\partial}{\partial z}\otimes d\bar z
\]
which is supported on $A(|t|^{2/3},|t|^{1/3})$.

The Higgs field associated to the variation of Hodge structures underlying $R^1\pi_*\bC_\cC$ is then $\theta({\textstyle\frac{\partial}{\partial t}}):H^0(C_t,\Omega_{C_t})\to H^1(C_t,\cO_{C_t}), $ $\eta\mapsto [\iota_\mu\eta]$ in Dolbeault cohomology. We write $\iota_\mu\eta=\mu \eta$ as usual. Choose a smooth frame $\eta_1,\dots,\eta_g$ for $\pi_*\Omega_{\cC/\Delta^*}=F^1(R^1\pi_*\bC_\cC)_\cO$ such that it is orthonormal with respect to the Hodge metric.  We therefore have
\[\theta({\textstyle\frac{\partial}{\partial t}})[\eta_j]= \sum_k \left(-i\int_{C_t}\mu\eta_j\wedge \eta_k\right)[\bar\eta_k].\]
Letting $s\coloneqq[\eta_1]\wedge\cdots\wedge [\eta_g]$ be the resulting section of the Hodge line bundle $L\coloneqq\det\pi_*\Omega_{\cC/\Delta^*}$, we compute
\[\theta({\textstyle\frac{\partial}{\partial t}})s= \sum_{j,k} \left(-i\int_{C_t}\mu\eta_j\wedge \eta_k\right)[\eta_1]\wedge\cdots\wedge [\bar \eta_k]\wedge\cdots\wedge [\eta_g]\,;\]
\begin{align*}\bar\theta({\textstyle\frac{\partial}{\partial \bar t}})\theta({\textstyle\frac{\partial}{\partial t}})s&=\sum_{j,k}\left(-i\int_{C_t}\mu\eta_j\wedge \eta_k\right)\left(i\int_{C_t}\bar\mu\bar\eta_k\wedge \bar \eta_j\right)s\\
&=\sum_{j,k}\left|\int_{C_t}\mu\eta_j\wedge\eta_k\right|^2s\\
&\leq\left(\sum_j\int_{C_t}|\mu|^2|\eta_j|^2\right)s.
\end{align*}
This last inequality is because on the level of forms we have the orthogonal harmonic decomposition $\mu\eta_j=\sum_{k}(-i\int\mu\eta_j\wedge \eta_k)\bar \eta_k+\bar\partial \alpha_j$ for a global function $\alpha_j$.

\subsection{Curvature estimates in plumbing families}
The curvature form $F$ of the Hodge bundle is $-[\theta,\bar\theta]$, so that $-[\theta,\bar\theta]s=\bar\theta({\textstyle\frac{\partial}{\partial \bar t}})\theta({\textstyle\frac{\partial}{\partial t}})s\otimes dt\wedge d\bar t$. We will use the computation from the previous section to prove:
\begin{prop}\label{curv comp}
Let $f:\Delta^*\to\cM_g$ be the above plumbing disk. Let $F$ be the curvature form of the Hodge line bundle $L$ on $\cM_g$. Then 
\begin{equation}\label{ineq}
f^*\left(\frac{i}{2\pi}F\right)\ll \left(\frac{1}{\log^2|t|}+\frac{1}{|\log^3|t||}\right)\left|\frac{dt}{t}\right|^2.\end{equation}
\end{prop}
We remark for later use that for $\psi(m)\coloneqq -\log(-\log m)-\frac{1}{\log m}$, the form appearing on the right in \eqref{ineq} is $4i\partial\bar\partial\psi(|t|^2)$.
\begin{rmk}
    The Schwarz lemma yields $f^*F\ll g\omega$, where $\omega$ is the Poincar\'e metric. Importantly, the genus does not appear in \eqref{ineq}, although because of the second term the comparison with the Poincar\'e metric becomes worse and worse far from the puncture.
\end{rmk}
\begin{proof}
We start with the following elementary estimate:
\begin{lem}
    Let $h$ be a holomorphic function on $A_0=A(r ,1)$ for $0<r<1$ with $\int_{A_0}|h\frac{dz}{z}|^2\leq 1$. Then
    \[\sup_{z\in A(r^{2/3},r^{1/3})}\left|h(z)\right|^2\ll \frac{1}{|\log r|}+\frac{1}{\log^2 r}\,.\]
\end{lem}
\begin{proof}
    Write $z=e^{i\zeta}$, so $A_0$ is the image of the strip $0<\Imag \zeta<|\log r|$. For any $\zeta$ in the middle third strip $\frac{1}{3}|\log r| <\Imag \zeta<\frac{2}{3}|\log r|$ the disk $B=B(\zeta,\frac{1}{3}|\log r|)$ of radius $\frac{1}{3}|\log r|$ around $\zeta$ is contained in the bigger strip, so by the mean value inequality
    \[|h(e^{i\zeta})|^2\ll \frac{1}{\log^2 r}\int_{B}|h(e^{i\zeta})|^2|d\zeta|^2\leq \frac{|\log r|+1}{\log^2 r}\int_{A_0}\left|h\frac{dz}{z}\right|^2\leq \frac{|\log r|+1}{\log^2 r}\]
    where the $|\log r|+1$ factor bounds the degree of $e^{i\zeta}$ restricted to $B$. 
\end{proof}
To continue with the proof of the proposition, set $A\coloneqq A(|t|^{2/3},|t|^{1/3})$ and write $\eta_j=h_j(z)\frac{dz}{z}$. Note that if $\|a\|=1$ then
\[\int_{C_t}\Big|\sum_j a_j\eta_j\Big|^2=1.\] 
Also note that by taking $a_j=\frac{\overline{h_j(z)}}{\sqrt{\sum_j|h_j(z)|^2}}$ we have
\[\sum_j|h_j(z)|^2\leq\sup_{\|a\|=1}\Big|\sum_ja_jh_j(z)\Big|^2.\]
Thus, applying the lemma to the bigger annulus $A(|t|,1)$ yields
\begin{align*}
    \sum_j\int_{C_t}|\mu|^2|\eta_j|^2&\ll \frac{1}{|t|^2\log^2|t|}\int_A\sum_j|\eta_j|^2\\
    &\leq\frac{1}{|t|^2\log^2|t|} \int_A\,\,\sup_{\|a\|=1}\Big|\sum_ja_jh_j(z)\Big|^2\left|\frac{dz}{z}\right|^2 \\
   &\ll\frac{1}{|t|^2\log^2|t|}\left( \frac{1}{|\log|t||}+\frac{1}{\log^2|t|} \right)\int_A\left|\frac{dz}{z}\right|^2\\
    &\ll\frac{1}{|t|^2\log^2|t|}\left( 1+\frac{1}{|\log|t||} \right).
\end{align*}
Combining this with the computation of the previous section yields the claim.
\end{proof}
We have the following asymptotic control on the modulus of an embedded nonseparating annulus (see \cite[(3.4)]{busersarnak} for the relation between capacity and modulus):
\begin{thm}[{Buser--Sarnak \cite[(3.17)]{busersarnak}}]\label{busersarnak}
Every smooth genus $g$ curve $C$ contains an embedded nonseparating annulus of modulus $Y\geq\frac{2\pi^2}{3}\frac{1}{\log (4g+3)}$.
\end{thm}
Finally we are now able to  prove the lower bound for the effective slope.
\begin{prop}\label{lower bound slope Mg}
The following lower bound holds for the effective slope of $\bar\cM_g$: 
$$\frac{1}{(\log g)^2}\ll s_{\bar\cM_g}.$$
\end{prop}
\begin{proof}
    Suppose $s\lambda-\delta$ is pseudo-effective for $s>0$, so that for any $\epsilon>0$ there are positive integers $a,b$ such that $a\lambda-(b+1)\delta$ is effective and $s\leq \frac{a}{b}\leq s+\epsilon$. There is then a section $\sigma\in H^0(\bar\cM_g,L^{\otimes a})$ of the power of the Hodge bundle $L$ (whose first Chern class is $c_1(L)=\lambda$), vanishing to order $b+1$ along the boundary $\partial\bar\cM_g$, whose class is $\delta$. Since $\sigma$ vanishes at the boundary, the norm $h(\sigma,\sigma)$ extends continuously and vanishes at the boundary, and therefore achieves its maximum at some point $[C]\in\cM_g$. Choose a nonseparating annulus of modulus $Y\gg \frac{1}{\log g}$ on $C$ and consider the resulting plumbing disk $\bar f:\Delta\to\bar\cM_g$, as in our setup. We may write $\sigma_1\coloneqq \bar f^*\sigma = t^{b}\sigma_0$ where $\sigma_0$ is a regular section of the (Schmid extension of the) Hodge bundle $\bar f^*(L^{\otimes a})$ which vanishes at the origin. By \Cref{curv comp},  for some absolute constant $K>0$,
    \[\phi(t)\coloneqq \frac{1}{a}\log h(\sigma_0,\sigma_0)+K\psi(|t|^2)=\frac{1}{a}\log h(\sigma_1,\sigma_1)-\frac{2b}{a}\log|t|+K\psi(|t|^2)\]
    is plurisubharmonic on $\Delta^*$ and is bounded from above near the origin. Hence it extends to a plurisubharmonic function on $\Delta$.  By the maximum principle for plurisubharmonic functions, for any $e^{-Y}<e^{-R}<1$, the maximum value of $\phi$ on the disk $|t|<e^{-R}$ is then achieved at a point of the boundary circle $|t|=e^{-R}$, and so
    \[\phi(e^{-Y})\leq \sup_{|t|=e^{-R}}\phi(t).\]
    On the other hand, since the maximum of $h(\sigma_1,\sigma_1)$ is achieved at $t=e^{-Y}$, we must have
    \[-\frac{b}{a}(-2Y)+K\psi(e^{-2Y})\leq -\frac{b}{a}(-2R)+K\psi(e^{-2R})\]
    and
    \[\frac{a}{b}\gg -\frac{Y-R}{\psi(e^{-2Y})-\psi(e^{-2R})}=\frac{Y-R}{\log(Y/R)+\frac{1}{2R}-\frac{1}{2Y}}.\]
    Taking for instance $R=Y/2$ and the $Y$ which is guaranteed by \Cref{busersarnak}, in the limit $\epsilon\to 0$ we deduce $s\gg \frac{1}{(\log g)^2}$.
\end{proof}

\section{The lower bound for $s_{\bar\cA_g}$}
In this section we give a complete derivation of an explicit lower bound for $s_{\bar\cA_g}$, thus showing that Tai's upper bound has the correct asymptotic decay rate. The idea goes back to Eichler and Freitag, and discussed in more modern terms in \cite{bruinier_et_al}. Our short and direct proof is similar to Poor and Yuen's \cite[Thm.~1.2]{pooryuen}, and is also similar in spirit to the derivation of the lower bound for $s_{\bar\cM_g}$. In place of plumbing families we use a nilpotent orbit (and also the Hodge metric), and in place of Buser and Sarnak's \Cref{busersarnak} bound for the modulus of a nonseparating annulus embedded in a Riemann surface we use the asymptotics of the minimal period length for principally polarized abelian varieties. The gain compared to \cite{pooryuen} is by using rank $2g$ lattices directly, as opposed to using rank $g$ lattices twice.

\smallskip
We think of $\cA_g$ as $\cA_g=\bfSp_{2g}(\bZ)\backslash\bH_g$ where $$\bH_g\coloneqq \{\tau\in\mathrm{Mat}_{g\times g}(\bC)\mid \tau^t=\tau; \ Y\coloneqq \Imag\tau>0\}.$$ A point $\tau\in\bH_g$ corresponds to a lattice $\Lambda_\tau=\bZ^g+\tau\bZ^g\subset\bC^g$ which is implicitly equipped with a framing by the standard symplectic lattice $(\bZ^{2g},q)$; the Hodge form on $\bC^g$ (and restriction to $\Lambda_\tau$) is then given by $h(u,u)=u^TY^{-1}\bar u$.

Given any point $x\in\cA_g$, let $u\in\Lambda_x$ be a primitive lattice vector with norm square $\delta\coloneqq h(u,u)$. Equipping the lattice with a framing so that $u$ is identified with the first basis vector, we write $\tau=\left(\begin{smallmatrix}
    \tau_{11}&w^T\\w&\tau' 
\end{smallmatrix}\right)$ at $x$, and denote $Y'\coloneqq \Imag\tau'$. Consider then the nilpotent orbit
\[\tilde f:\bH\coloneqq \{\zeta\in\bC\mid y\coloneqq \Imag\zeta>0\}\to\bH_g,\hspace{2em}\zeta\mapsto \left(\begin{matrix}
    \tau_{11}+\zeta-i\delta^{-1}&w^T\\w&\tau'
\end{matrix}\right).\]
Observe then that $\delta=\frac{\det Y'}{\det Y}$. Also observe that the image of this map is contained in $\bH_g$, since for $Y$ positive definite, $Y+\lambda e_1e_1^T$ is positive definite so long as $$0<\det(Y-\lambda e_1e_1^T)=\det Y-\lambda\det Y'.$$ This orbit descends to give a map $f:\Delta^*\to\cA_g$ whose completion $\bar f:\Delta\to\cA_g'$ has multiplicity one at the boundary. Note that $f(e^{-2\pi/\delta})=x$, where we use the usual coordinate $t=e^{2\pi i \zeta}$ on $\Delta^*$.

Let $\delta_{2g}\coloneqq\max_{x\in\cA_g}\min_{u\in \Lambda_x} h(u,u)$ be the square of the maximum over $\cA_g$ of the norm of the minimal period.  We have the following result on minimal period lengths due to Blichfeldt (for the upper bound) and Buser--Sarnak (for the lower bound):
\begin{thm}[{Blichfeldt \cite[p.605]{blichfeldt} (see \cite[Thm 2.2]{bruinier_et_al}) and Buser--Sarnak \cite[(1.12)]{busersarnak}}]\label{busersarnakAg} We have
\[\frac{\sqrt[g]{2}\sqrt[g]{g!}}{\pi}\leq\delta_{2g}\leq \frac{2\sqrt[g]{(g+1)!}}{\pi }.\]
\end{thm} By the same argument as in \Cref{lower bound slope Mg} we can now prove the main result on $s_{\bar\cA_g}$.

\begin{proof}[Proof of the lower bound in \Cref{thm:barAg}]
As in \Cref{lower bound slope Mg}, if $\sigma\in H^0(\bar\cA_g,L^{\otimes a})$ is a section of $L^{\otimes a}$ with vanishing order $b+1$ along the boundary, then let $x\in\cA_g$ be the point where $h(\sigma,\sigma)$ is maximal, and consider the above nilpotent orbit $f:\Delta^*\to\cA_g$ associated to some primitive vector $u$; we must then have $\delta\coloneqq h(u,u)\leq \delta_{2g}$. We write $\sigma_1\coloneqq f^*\sigma=t^b\sigma_0$ with $t=e^{2\pi i \zeta}$ as before. For the usual trivialization of the Hodge bundle $L$ on $\bH_g$, the Hodge metric is given by $\det \Imag\tau=\det Y$, so if $\pi:\bH\to\Delta^*$ is the covering map and we write $\pi^*\sigma_0=F(\zeta)$ with respect to this trivialization, then 
\begin{align*}h(\sigma_1,\sigma_1)&=|t|^{2b}|F(\zeta)|^2(\det \Imag \tilde f(\zeta))^a \\
&= |t|^{2b}|F(\zeta)|^2\left(\det Y+(y-\delta^{-1})\det Y'\right)^a\\
&=|t|^{2b}|F(\zeta)|^2(\det Y')^ay^a.
\end{align*}
Thus,
\[\frac{1}{a}\log|F(\zeta)|^2=\frac{1}{a}\log h(\sigma_1,\sigma_1)-\frac{2b}{a}(-2\pi y)-\log y-\log\det Y'\]
is plurisubharmonic, and $h(\sigma_1,\sigma_1)$ achieves its maximum at $\zeta=iy_0\coloneqq i\delta^{-1}$, so we deduce by the maximum principle for any $0<y\leq y_0$ that
    \[-\frac{2b}{a}\left(-2\pi y_0\right)-\log y_0\leq -\frac{2b}{a}(-2\pi y)-\log y\]
    and
    \[\frac{a}{b}\geq 4\pi\frac{y_0-y}{\log(y_0/y)}.\]
    In the limit $y\to y_0$ we deduce $s_{\bar\cA_g}\geq 4\pi y_0\geq \frac{4\pi}{\delta_{2g}}$, and using the upper bound from \Cref{busersarnakAg} the proof is complete. 
\end{proof}

\printbibliography 
\end{document}